\documentclass[smallextended]{svjour3}

\usepackage{graphicx}
\usepackage{amscd,amsfonts,amssymb,amsmath,latexsym,array}
\usepackage{enumitem}
\usepackage{mathptmx}
\providecommand{\diff}{\mathop{}\!\mathrm{d}}
\newcommand{\bbp}{\mathbb{P}}
\newcommand{\bbe}{\mathbb{E}}

\begin{document}

\title{The critical case of the ruin problem with proportional investment:
a logarithmic correction via integro-differential equations}

\titlerunning{The critical case of the ruin problem with investment}

\author{Platon Promyslov}

\authorrunning{P. Promyslov}

\institute{Platon Promyslov \at
  HSE University, Faculty of Computer Science, Moscow, Russia\\
  \email{platon.promyslov@gmail.com}}

\date{Received: date / Accepted: date}

\maketitle

\begin{abstract}
We study ultimate ruin in a Cram\'er--Lundberg model with a fixed proportion of capital invested in a risky asset following a geometric Brownian motion. The focus is the boundary where the claim-tail and investment indices coincide and the pure power law acquires an integrated slowly varying correction. For finite-mean claims with sufficiently smooth tails, this leading critical asymptotic is known from the work of Gaier and Grandits. We give a direct integro-differential proof that requires neither a finite mean nor smoothness of the claim distribution, thereby also covering infinite-mean claims. The analysis identifies the ruin probability asymptotically with the tail of the associated stochastic perpetuity, yielding the exact constant and a consequence for the deficit at ruin. For Pareto-type tails we also prove a second-order expansion. The same method gives the claim-tail-dominated formula below the critical index, and a conditional theorem covers two-sided jumps. For the annuity model, Dufresne's perpetuity identity gives a universal upper bound without a logarithmic correction. Numerical illustrations compare Monte Carlo estimates with a deterministic Volterra solver.
\end{abstract}

\section{Introduction}
\label{sec:intro}

An insurance company invests a fixed fraction $\kappa\in(0,1]$ of its capital in a risky asset with drift $a$ and volatility $\sigma>0$; the remaining fraction earns the risk-free rate $r\ge0$. Its reserve $X=(X_t)_{t\ge0}$ satisfies
\begin{equation}
\label{eq:sde}
\diff X_t=\bigl((a-r)\kappa+r\bigr)X_t\diff t
+\kappa\sigma X_t\diff W_t+\diff P_t,\qquad X_0=u,
\end{equation}
where $W$ is a standard Wiener process and $P_t=ct-\sum_{i=1}^{N_t}\xi_i$. Here $c>0$, $N$ is a Poisson process of intensity $\lambda>0$, and the claims $(\xi_i)$ are i.i.d. positive random variables with distribution function $F$, independent of $N$ and $W$. Put
\[
\tau^u:=\inf\{t\ge0:X_t\le0\},\qquad
\Phi(u):=\bbp(\tau^u=\infty),\qquad \Psi:=1-\Phi .
\]
Write $\tilde a:=(a-r)\kappa+r$ and $\tilde\sigma:=\kappa\sigma$. We use the parameters
\begin{equation*}
\gamma:=\frac{2\tilde a}{\tilde\sigma^2},\qquad
\alpha:=\frac{2c}{\tilde\sigma^2},\qquad
\mu:=\frac{2\lambda}{\tilde\sigma^2},\qquad
\beta:=\gamma-1,
\end{equation*}
and assume $\gamma>1$; for $\gamma\le1$ ruin is certain
\cite{Paulsen1998}, see also
\cite[Thm.~2.4]{PergamenshchikovZeitouny2006}. Since $c>0$, ruin in this
one-sided model occurs only by a downward jump.

\subsection{Previous work and the position of the critical case}
\label{subsec:literature}

Paulsen's generalized Ornstein--Uhlenbeck framework linked ruin with investments to exponential functionals and perpetuities
\cite{Paulsen1993}; Paulsen and Gjessing developed the stochastic-return
model and its integro-differential formulation
\cite{PaulsenGjessing1997}. Power-tail ruin asymptotics were established
for exponentially distributed claims by Frolova, Kabanov, and Pergamenshchikov \cite{Frolova2002} and studied in greater generality by Kalashnikov and Norberg \cite{KalashnikovNorberg2002}. Pergamenshchikov and Zeitouny obtained sharp power-order bounds for random bounded premium rates and exact power asymptotics in specified premium regimes
\cite{PergamenshchikovZeitouny2006,Pergamenshchikov2009}. On the
probabilistic side, these results belong to the Kesten--Goldie theory of stochastic recurrences and implicit renewal equations
\cite{Kesten1973,Goldie1991}.

For heavy-tailed claims, Grandits studied the integro-differential equation under a small positive-moment condition and proved a Karamata-type theorem
\cite{Grandits2004}. Gaier and Grandits obtained the full regularly varying
asymptotics, including the critical case, for twice continuously differentiable claim tails \cite[Thm.~7, Cors.~14 and~15]{GaierGrandits2004}; see also the account in \cite[Sect.~5]{Paulsen2008}. Hult and Lindskog studied finite-time ruin under general semimartingale investments and heavy-tailed claims
\cite{HultLindskog2011}; their earlier stochastic-integral theorem
\cite{HultLindskog2007} is also useful for the discounted claim sum in the
present model. The direct analysis of integro-differential equations (IDEs) has developed in parallel: Kabanov and Pukhlyakov proved smoothness for two-sided jumps with twice differentiable jump densities and reduced the IDE to an ODE for exponential jumps \cite{KabanovPukhlyakov2022}; Antipov and Kabanov treated the non-life IDE for continuous $F$ under $\bbe[\xi^\beta]<\infty$ \cite[Thm.~1]{Antipov2026}; and viscosity methods were used by Belkina and Kabanov \cite{BelkinaKabanov2016}. The existence, regularity, and identification results needed below are taken from
\cite{PromyslovIDE2026,PromyslovIDE2026arXiv}.

Three regimes delineate the boundary studied here.
\begin{enumerate}[label=(\alph*),leftmargin=2.2em]
\item If $\bbe[\xi^\beta]<\infty$, then
$\Psi(u)\sim C_\infty u^{-\beta}$ for some $C_\infty>0$
  \cite[Thm.~1(iii)]{PromyslovIDE2026,PromyslovIDE2026arXiv}; for smooth
finite-mean claims the corresponding results are also given by Gaier and Grandits \cite[Thm.~7]{GaierGrandits2004}. An explicit integral representation of the constant is given in
  \cite[eq.~(11)]{PromyslovIDE2026}; the corresponding equation in
  \cite{PromyslovIDE2026arXiv} is (10).
\item If $\bbe[\xi^\beta]=\infty$, then $u^\beta\Psi(u)\to\infty$
  \cite[Thm.~1(iii)]{PromyslovIDE2026,PromyslovIDE2026arXiv}.
\item If $\bar F$ is regularly varying of index $-\rho$ with
$0<\rho<\beta$, the asymptotics is claim-tail dominated
  \cite[Cor.~14]{GaierGrandits2004}.
\end{enumerate}
The critical case is the boundary between (a) and (c). For $u\ge1$ define
\begin{equation}
\label{eq:critical_tail}
\ell(u):=u^\beta\bar F(u),\qquad
\bar F(u)=\ell(u)u^{-\beta},
\end{equation}
where $\ell$ is slowly varying on $[1,\infty)$, and set
\begin{equation}
\label{eq:tildel}
\tilde\ell(u):=\int_1^u\frac{\ell(s)}{s}\diff s .
\end{equation}
Under \eqref{eq:critical_tail}, $\tilde\ell(\infty)=\infty$ is equivalent to $\bbe[\xi^\beta]=\infty$, whereas $\bbe[\xi^r]<\infty$ for every $r<\beta$. Indeed, $\bbe[\xi^\beta]=\beta\int_0^\infty t^{\beta-1}\bar F(t)\diff t$.

For proportional investment and claims with a twice continuously differentiable, regularly varying tail of index $-\rho$, $\rho>1$, Gaier and Grandits \cite[Thm.~7, Cors.~14 and~15]{GaierGrandits2004} obtained the asymptotics in all three regimes. In particular, for $\beta>1$, on the boundary $\rho=\beta$ with $\tilde\ell(\infty)=\infty$, their Corollary~15 gives \eqref{eq:main}; the upper limit of the integral in their formula (75) is misprinted as infinity rather than $x$. Earlier, Paulsen \cite{Paulsen2002} treated the regime $\rho<\beta$ by transform methods.

The present paper extends their analysis by removing the restriction $\rho>1$, thus covering claims with infinite mean ($\beta\le1$), and by removing the smoothness requirement on $F$, again under $F(0)=0$ only; in addition, it identifies the ruin probability with the associated perpetuity tail, proves a second-order expansion for Pareto-type tails, and treats two-sided jumps. The a priori bound of Lemma~\ref{lem:apriori} sharpens the iterative estimates of
\cite[Lemma~3.5]{Grandits2004} and \cite[Prop.~11]{GaierGrandits2004},
which use the finiteness of the mean.

\begin{theorem}
\label{thm:main}
Assume $F(0)=0$, $\gamma>1$, and that $\ell$ in
\eqref{eq:critical_tail} is slowly varying with
$\tilde\ell(\infty)=\infty$. Then
\begin{equation}
\label{eq:main}
\Psi(u)\sim\frac{\mu}{\beta}u^{-\beta}\tilde\ell(u),
\qquad u\to\infty .
\end{equation}
In particular, if $\bar F(u)\sim c_0u^{-\beta}$, then $\Psi(u)\sim(\mu c_0/\beta)u^{-\beta}\ln u$.
\end{theorem}

\begin{remark}[The arXiv statement at the critical boundary]
Only the divergence $u^\beta\Psi(u)\to\infty$ from
\cite[Thm.~1(iii)]{PromyslovIDE2026,PromyslovIDE2026arXiv} is used above. The arXiv
version \cite{PromyslovIDE2026arXiv} additionally states that, when $\bbe[\xi^\beta]=\infty$, $\Psi(u)\sim\mathrm{const}\cdot\bar F(u)$ for subexponential claims. That assertion applies to regularly varying tails of index $-\rho$ with $\rho<\beta$ (Remark~\ref{rem:subcritical}), but not on the boundary $\rho=\beta$: Theorem~\ref{thm:main} gives
\[
\frac{\Psi(u)}{\bar F(u)}
\sim\frac{\mu}{\beta}\frac{\tilde\ell(u)}{\ell(u)}\longrightarrow\infty .
\]
\end{remark}

The boundary phenomenon for the additive term of a stochastic recurrence is covered by Damek and Ko\l odziejek: when the Cram\'er exponent is $\beta$ and the additive noise has tail $x^{-\beta}L(x)$ with infinite $\beta$-moment, the perpetuity tail is proportional to $x^{-\beta}\int_0^xL(t)t^{-1}\diff t$
\cite[Thm.~1.1, eq.~(8)]{DamekKolodziejek2020}. Combined with Paulsen's
identity relating $\Psi(u)$ to the tail of the associated perpetuity, this already yields the \emph{order} $\Psi(u)\asymp u^{-\beta}\tilde\ell(u)$; the precise bounds are recalled in Section~\ref{sec:renewal}. The IDE analysis identifies the asymptotic equivalence $\Psi(u)\sim\bbp(Y_\infty>u)$ and hence the constant $\mu/\beta$.

Our proof is independent of the Damek--Ko\l odziejek theorem. From
\cite{PromyslovIDE2026,PromyslovIDE2026arXiv} we use only existence,
regularity, and identification of the survival function and its derivative. The tail analysis starts from an a priori lemma whose inputs are $g\ge0$, $\int g\le1$, an integral inequality, and the tail assumption. The forcing contains both the residue $\Phi(0+)\bar F$ and a convolution. Their sum is asymptotically $\bar F$, so $\Phi(0+)$ cancels. This cancellation also occurs for regularly varying tails of index $-\rho$ with $\rho<\beta$ (Remark~\ref{rem:subcritical}). The critical feature is that $t^{\gamma-2}\bar F(t)=\ell(t)/t$, whose integral generates the slowly varying factor $\tilde\ell$.

The paper is organized as follows. Section~\ref{sec:volterra} states the analytical input and gives the heuristic. Section~\ref{sec:proof} contains the direct proof and the second-order expansion. Section~\ref{sec:renewal} makes the renewal comparison precise and derives the deficit-at-ruin corollary. Section~\ref{sec:annuity} proves a universal upper bound for the annuity model. Section~\ref{sec:mixed} gives a two-sided theorem under explicit analytic hypotheses, and Section~\ref{sec:numerics} presents the numerical checks.

\section{The Volterra equation and the heuristic}
\label{sec:volterra}

As established in \cite{PromyslovIDE2026,PromyslovIDE2026arXiv}, the survival function satisfies the following equation either in the classical sense or almost everywhere, depending on the regularity of $F$:
\begin{equation}
\label{eq:ide}
\tfrac12\tilde\sigma^2u^2\Phi''(u)
+\tilde au\Phi'(u)+c\Phi'(u)
=\lambda\int_0^\infty\bigl(\Phi(u)-\Phi(u-y)\bigr)\diff F(y),
\end{equation}
where $\Phi(x)=0$ for $x\le0$ and $\Phi(\infty)=1$. The source assumes $F(0)=0$, $\gamma>1$, and $\bbe[\xi^\varepsilon]<\infty$ for some $\varepsilon>0$; no density is required. In the critical setting the last condition holds for every $0<\varepsilon<\beta$.

With $g:=\Phi'$ and $(Bg)(u):=\int_0^ug(u-y)\bar F(y)\diff y$, integration by parts gives
\begin{equation}
\label{eq:ide_g}
u^2g'(u)+(\gamma u+\alpha)g(u)
=\mu\bigl[\Phi(0+)\bar F(u)+(Bg)(u)\bigr].
\end{equation}
This equation holds for almost every $u$, and pointwise when $F$ is continuous; the almost-everywhere version suffices below. Multiplying by $u^{\gamma-2}e^{-\alpha/u}$ and integrating yields
\begin{equation}
\label{eq:volterra}
u^\gamma e^{-\alpha/u}g(u)
=\mu\int_0^ut^{\gamma-2}e^{-\alpha/t}
\bigl[\Phi(0+)\bar F(t)+(Bg)(t)\bigr]\diff t,\qquad u>0 .
\end{equation}

Statement and equation numbers in the next paragraph follow the journal version \cite{PromyslovIDE2026}; statement numbers in the arXiv version
\cite{PromyslovIDE2026arXiv} are different. Theorem~1(i)--(ii) and
Lemmas~2--4 provide a continuous, strictly positive, bounded, and integrable function $g$ on $(0,\infty)$. Proposition~6 identifies
\begin{align}
\label{eq:identification}
\Phi(u)&=\Phi(0+)+\int_0^ug(z)\diff z,\\
\int_0^\infty g(z)\diff z&=1-\Phi(0+),\qquad
\Psi(u)=\int_u^\infty g(z)\diff z .\notag
\end{align}
Proposition~5 is the auxiliary absolute-continuity statement used in this identification. Equation~(5) is the Volterra equation
\eqref{eq:volterra}, eq.~(8) is the normalization of $\Phi(0+)$, and
eq.~(10) is its integrated form. For $F$ continuous near zero, an earlier existence and identification result is also given by Grandits
\cite[Thm.~3.1 and eq.~(12)]{Grandits2004}. The tail estimates below are
derived directly from these equations.

Set
\begin{equation}
\label{eq:Hw}
H(u):=u^\gamma e^{-\alpha/u}g(u),\qquad w(u):=u^\gamma g(u).
\end{equation}
Since $e^{-\alpha/u}\to1$, $H$ and $w$ have the same asymptotics. Suppose, heuristically, that $w$ is slowly varying. In the decomposition
\begin{equation}
\label{eq:split}
(Bg)(t)=\int_0^{t/2}g(t-y)\bar F(y)\diff y
+\int_0^{t/2}g(z)\bar F(t-z)\diff z,
\end{equation}
regular variation and $\int_0^\infty g=1-\Phi(0+)$ suggest that the second term is $(1-\Phi(0+))\bar F(t)$, while the first is smaller. Then
\begin{equation}
\label{eq:forcing_heuristic}
\Phi(0+)\bar F(t)+(Bg)(t)\sim\bar F(t).
\end{equation}
Substitution into \eqref{eq:volterra} suggests
\[
H(u)\sim\mu\int_1^u t^{\gamma-2}\ell(t)t^{-\beta}\diff t =\mu\tilde\ell(u),
\]
and hence $g(u)\sim\mu u^{-\gamma}\tilde\ell(u)$. Karamata's theorem then leads to \eqref{eq:main}. The next section turns this computation into a proof, with an a priori bound obtained before the convolution asymptotics.

\section{Direct proof of Theorem~\ref{thm:main}}
\label{sec:proof}

\begin{lemma}[A priori bound]
\label{lem:apriori}
Let $\gamma>1$, let $g\ge0$ be measurable with $\int_0^\infty g\le1$, and suppose that for some $C_0<\infty$ and all $u\ge1$
\begin{equation}
\label{eq:apriori_assumption}
u^\gamma g(u)\le C_0+C_0\int_1^u t^{\gamma-2}
\bigl(\bar F(t)+(Bg)(t)\bigr)\diff t .
\end{equation}
Under \eqref{eq:critical_tail}--\eqref{eq:tildel} and $\tilde\ell(\infty)=\infty$, one has $u^\gamma g(u)=O(\tilde\ell(u))$.
\end{lemma}

\begin{proof}
Since $\bar F\le1$, $(Bg)(t)\le1$, and $\gamma>1$, the assumed inequality first gives $u^\gamma g(u)\le Cu^{\gamma-1}$, hence $g(u)\le Cu^{-1}$ for $u\ge1$. Now suppose that $g(u)\le C_bu^{-b}$ for $u\ge1$ and some $b\ge1$. For $t\ge2$, splitting the convolution at $t/2$ gives
\begin{align*}
(Bg)(t)
&\le\sup_{z\ge t/2}g(z)\,J(t/2)+\bar F(t/2)\int_0^{t/2}g(z)\diff z\\
&\le2^bC_bt^{-b}J(t)+\bar F(t/2),
\qquad J(t):=\int_0^t\bar F(y)\diff y .
\end{align*}
Karamata's theorem for $\beta<1$ and direct estimates for $\beta\ge1$ yield, for every $\delta>0$, $J(t)=O(t^{(1-\beta)^++\delta})$. Also, for $u\ge2$,
\[
\int_2^ut^{\gamma-2}\bar F(t/2)\diff t
=2^\beta\tilde\ell(u/2),
\]
so the integral over $[1,u]$ is $O(\tilde\ell(u))$. Consequently, with $q_\star:=(\beta-1)^+$,
\begin{equation}
\label{eq:iteration_integral}
u^\gamma g(u)\le C+C\int_2^u t^{-b+q_\star+\delta}\diff t
+C\tilde\ell(u).
\end{equation}

Put $m:=\min\{\beta,1\}$ and fix $\delta_0\in(0,m/4)$. If $b\le\max\{\beta,1\}$, choose $\delta\in(0,\delta_0)$ such that $-b+q_\star+\delta>-1$ (at $b=\max\{\beta,1\}$ this holds for every $\delta$, since then $-b+q_\star=-1$). Then \eqref{eq:iteration_integral} implies
\[
g(u)=O\bigl(u^{-(b+m-\delta)}\bigr) +O\bigl(u^{-\gamma}\tilde\ell(u)\bigr).
\]
Since $\tilde\ell(u)=o(u^\varepsilon)$ for every $\varepsilon>0$, this gives $g(u)=O(u^{-b'})$ with $b':=b+m-2\delta_0$. Here $b'<\gamma$ and $b'\ge b+m/2$. The step is applicable also at the boundary $b=\max\{\beta,1\}$, where the integral in
\eqref{eq:iteration_integral} is $O(u^{\delta})$ and the step overshoots
to $b'>\max\{\beta,1\}$; each step increases $b$ by at least $m/2$, hence after finitely many iterations $b>\max\{\beta,1\}$. Choosing $\delta>0$ small enough then makes the integral in
\eqref{eq:iteration_integral} convergent, and the desired bound follows
because $\tilde\ell(u)\to\infty$.
\end{proof}

Equation \eqref{eq:volterra} and \eqref{eq:identification} imply the hypothesis of Lemma~\ref{lem:apriori}: for $u\ge1$, use $e^{-\alpha/t}\le1$, $e^{\alpha/u}\le e^\alpha$, $\Phi(0+)\le1$, and $(Bg)(t)\le1$. The integral over $[0,1]$ is finite because $\gamma>1$. Therefore
\begin{equation}
\label{eq:main_apriori}
w(u)=u^\gamma g(u)=O(\tilde\ell(u)).
\end{equation}

\begin{lemma}[Convolution asymptotics]
\label{lem:conv}
Under the hypotheses of Theorem~\ref{thm:main},
\[
(Bg)(t)\sim(1-\Phi(0+))\bar F(t),\qquad t\to\infty .
\]
\end{lemma}

\begin{proof}
For the second term in \eqref{eq:split}, regular variation gives $\bar F(t-z)/\bar F(t)\to1$ for each fixed $z$. For $0\le z\le t/2$ the ratio is bounded by $\bar F(t/2)/\bar F(t)\to2^\beta$. Dominated convergence with the finite reference measure $g(z)\diff z$ yields
\[
\int_0^{t/2}g(z)\bar F(t-z)\diff z
\sim\bar F(t)\int_0^\infty g(z)\diff z
=(1-\Phi(0+))\bar F(t).
\]
For the first term, \eqref{eq:main_apriori} and monotonicity of $\tilde\ell$ give
\begin{equation}
\label{eq:first_convolution_bound}
\int_0^{t/2}g(t-y)\bar F(y)\diff y
\le\frac{\sup_{t/2\le z\le t}w(z)}{(t/2)^\gamma}J(t)
=O\bigl(\tilde\ell(t)t^{-\gamma}J(t)\bigr).
\end{equation}
Dividing by $\bar F(t)=\ell(t)t^{-\beta}$ produces $O((\tilde\ell(t)/\ell(t))J(t)/t)$. If $\beta>1$, $J$ is bounded and $\tilde\ell/\ell=o(t)$. If $\beta=1$, $J(t)=O(\tilde\ell(t))$, and slow variation gives $\tilde\ell(t)^2/(\ell(t)t)\to0$. If $0<\beta<1$, Karamata's theorem gives $J(t)\sim\ell(t)t^{1-\beta}/(1-\beta)$, so the ratio is $O(\tilde\ell(t)t^{-\beta})\to0$. Thus the first term is $o(\bar F(t))$.
\end{proof}

\begin{proof}[Proof of Theorem~\ref{thm:main}]
Lemma~\ref{lem:conv} gives
\[
\Phi(0+)\bar F(t)+(Bg)(t)=\bar F(t)(1+o(1)).
\]
Let $\varepsilon>0$ and choose $t_0\ge1$ such that
\[
\bigl|\Phi(0+)\bar F(t)+(Bg)(t)-\bar F(t)\bigr|
\le\varepsilon\bar F(t),\qquad t\ge t_0 .
\]
By \eqref{eq:volterra}, for $u\ge t_0$,
\[
\left|H(u)-\mu\int_{t_0}^ut^{\gamma-2}e^{-\alpha/t}\bar F(t)\diff t\right|
\le C(t_0)+\varepsilon\mu\tilde\ell(u).
\]
Moreover,
\[
0\le\int_1^\infty(1-e^{-\alpha/t})\frac{\ell(t)}t\diff t
\le\alpha\int_1^\infty\frac{\ell(t)}{t^2}\diff t<\infty,
\]
and hence $\int_{t_0}^ut^{\gamma-2}e^{-\alpha/t}\bar F(t)\diff t =\tilde\ell(u)+O(1)$. Since $\tilde\ell(u)\to\infty$ and $\varepsilon$ is arbitrary, $H(u)\sim\mu\tilde\ell(u)$. Therefore
\begin{equation}
\label{eq:g_asymp}
g(u)\sim\mu u^{-\gamma}\tilde\ell(u).
\end{equation}
The function $\tilde\ell$ is slowly varying
\cite[Prop.~1.5.9a]{BGT1987}. Karamata's theorem for the convergent tail
integral now gives
\[
\Psi(u)=\int_u^\infty g(z)\diff z
\sim\mu\int_u^\infty z^{-\gamma}\tilde\ell(z)\diff z
\sim\frac{\mu}{\beta}u^{-\beta}\tilde\ell(u).
\]
If $\bar F(u)\sim c_0u^{-\beta}$, then $\tilde\ell(u)\sim c_0\ln u$.
\end{proof}

\begin{proposition}[Second order for Pareto-type tails]
\label{prop:second}
Assume $F(0)=0$, $\gamma>1$, and $\bar F(u)=c_0u^{-\beta}(1+O(u^{-\delta}))$ for some $c_0,\delta>0$. Then the limit
\[
C_H:=\lim_{u\to\infty}\bigl(H(u)-\mu c_0\ln u\bigr)
\]
exists and is finite, and
\begin{equation}
\label{eq:second_order}
\Psi(u)=\frac{\mu c_0}{\beta}u^{-\beta}
\bigl(\ln u+c_1+o(1)\bigr),
\qquad c_1:=\frac1\beta+\frac{C_H}{\mu c_0}.
\end{equation}
\end{proposition}

\begin{proof}
By \eqref{eq:main_apriori}, $g(z)\le Cz^{-\gamma}\ln(e+z)$ for $z\ge1$, and $\Psi(t)=O(t^{-\beta}\ln t)$ as $t\to\infty$. Put $f(t):=\Phi(0+)\bar F(t)+(Bg)(t)$. By \eqref{eq:split},
\begin{align*}
f(t)-\bar F(t)
={}&\int_0^{t/2}g(z)\bigl[\bar F(t-z)-\bar F(t)\bigr]\diff z
-\bar F(t)\Psi(t/2)\\
&+\int_0^{t/2}g(t-y)\bar F(y)\diff y .
\end{align*}
For $0\le z\le t/2$ the tail assumption gives
\[
\left|\frac{\bar F(t-z)}{\bar F(t)}-1\right|
\le C\bigl(z/t+t^{-\delta}\bigr),
\]
and
\[
\int_0^{t/2}zg(z)\diff z
=O\bigl(1+t^{1-\beta}\ln^2(e+t)\bigr).
\]
The last integral in the display for $f-\bar F$ is $O(t^{-\gamma}\ln t\,J(t))$ by \eqref{eq:first_convolution_bound}. Combining these bounds with the estimate for $\Psi$ and the usual growth bounds for $J$ yields, for every $\theta<\min\{\beta,1,\delta\}$,
\begin{equation}
\label{eq:forcing_second}
|f(t)-\bar F(t)|\le C_\theta\bar F(t)t^{-\theta}.
\end{equation}
Since $t^{\gamma-2}e^{-\alpha/t}\bar F(t) =c_0t^{-1}(1+O(t^{-\min\{1,\delta\}}))$, equations \eqref{eq:volterra} and \eqref{eq:forcing_second} imply
\[
H(u)=\mu c_0\ln u+C_H+O(u^{-\theta}),
\]
including existence of the finite limit $C_H$.

Finally, $g(u)=u^{-\gamma}e^{\alpha/u}H(u)$ and
\[
\int_u^\infty z^{-\gamma}\ln z\diff z
=u^{-\beta}\left(\frac{\ln u}{\beta}+\frac1{\beta^2}\right),
\qquad
\int_u^\infty z^{-\gamma}\diff z=\frac{u^{-\beta}}{\beta}.
\]
The factors $e^{\alpha/u}=1+O(u^{-1})$ and the remainder $O(u^{-\theta})$ contribute only $o(1)$ inside the parentheses after integration over $(u,\infty)$. This proves \eqref{eq:second_order}.
\end{proof}

\begin{remark}[Regularly varying claims below the critical index]
\label{rem:subcritical}
The same method recovers the constant of Gaier and Grandits
\cite[Cor.~14]{GaierGrandits2004} and extends it to all $0<\rho<\beta$
without their smoothness or finite-mean restrictions. Suppose $\bar F(u)=L(u)u^{-\rho}$ for $u\ge1$, with $L$ slowly varying and $0<\rho<\beta$. Repeating the iteration of Lemma~\ref{lem:apriori}, now with $J(t)=O(t^{(1-\rho)^++\delta})$ and $\int_1^ut^{\gamma-2}\bar F(t/2)\diff t=O(u^{\beta-\rho}L(u))$, turns $g(u)=O(u^{-b})$ into
\begin{equation}
\label{eq:subcritical_step}
g(u)=O\bigl(u^{-(b+\min\{1,\rho\}-\delta)}\bigr)
+O\bigl(u^{-1-\rho}L(u)\bigr).
\end{equation}
For a fixed sufficiently small $\delta>0$, finitely many steps give $b>\max\{1,\rho\}+2\delta$. At that point the convolution contribution to $u^\gamma g(u)$ is
\[
O\bigl(u^{\beta-b+(1-\rho)^++\delta}\bigr)+O(1) =o\bigl(u^{\beta-\rho}L(u)\bigr),
\]
and therefore $g(u)=O(u^{-1-\rho}L(u))$.

The first convolution integral in \eqref{eq:split} is consequently
\[
O\bigl(\bar F(t)J(t)/t\bigr)=o(\bar F(t)),
\]
because $J(t)/t\to0$. Dominated convergence again gives
\[
(Bg)(t)\sim(1-\Phi(0+))\bar F(t).
\]
Consequently,
\[
H(u)\sim\mu\int_1^ut^{\gamma-2}\bar F(t)\diff t
\sim\frac{\mu}{\beta-\rho}u^{\beta-\rho}L(u),
\]
and Karamata's theorem gives
\begin{equation}
\label{eq:subcritical_constant}
\Psi(u)\sim\frac{\mu}{\rho(\beta-\rho)}u^{-\rho}L(u),
\end{equation}
in agreement with \cite[Cor.~14]{GaierGrandits2004}. At $\rho=\beta$, only the first integration changes: the factor $(\beta-\rho)^{-1}u^{\beta-\rho}L(u)$ is replaced by the critical primitive $\tilde\ell(u)$; the second integration still contributes $1/\rho$, evaluated as $1/\beta$.
\end{remark}

\section{The renewal-theoretic comparison}
\label{sec:renewal}

Write $X_t=e^{V_t}(u-Y_t)$, where
\[
V_t=(\tilde a-\tilde\sigma^2/2)t+\tilde\sigma W_t,\qquad Y_t=-\int_{(0,t]}e^{-V_{s-}}\diff P_s.
\]
Then $\Psi(u)=\bbp(\sup_{t\ge0}Y_t\ge u)$. Since $V_t/t\to\tilde\sigma^2\beta/2>0$ and $\bbe[\log^+\xi]<\infty$, the finite limit $Y_\infty$ exists almost surely. It satisfies $Y_\infty\stackrel{d}=MY_\infty+Q$ with $M=e^{-V_1}$ and $Q=Y_1$. The cumulant and its tilted mean are
\begin{align*}
K(q)&:=\log\bbe[M^q]=\tfrac12\tilde\sigma^2q(q-\beta),
\qquad K(\beta)=0,\\
\mu_\beta&:=\bbe[M^\beta\log M]=K'(\beta)
=\tfrac12\tilde\sigma^2\beta>0 .
\end{align*}

Paulsen's hitting-time identity \cite{Paulsen1993} has a short direct proof. On $\{\tau^u=\infty\}$ we have $Y_\infty\le u$, while on $\{\tau^u<\infty\}$ the strong Markov property gives
\[
Y_\infty=Y_{\tau^u}+e^{-V_{\tau^u}}Y'_\infty,\qquad Y_{\tau^u}=u-e^{-V_{\tau^u}}X_{\tau^u},
\]
with an independent copy $Y'_\infty$ of $Y_\infty$. Consequently,
\[
\{Y_\infty>u\}=\{\tau^u<\infty,\ Y'_\infty>X_{\tau^u}\},
\]
and taking probabilities yields
\begin{equation}
\label{eq:paulsen_identity}
\bar G(u)=\bbe[\bar G(X_{\tau^u});\tau^u<\infty],
\qquad \bar G(x):=\bbp(Y_\infty>x).
\end{equation}
Here $\bbp(Y_\infty>0)>0$: a single sufficiently large early claim exceeds the finite total discounted premium with positive probability. Since $X_{\tau^u}\le0$ on $\{\tau^u<\infty\}$ and $\bar G$ is nonincreasing,
\begin{equation}
\label{eq:paulsen_bounds}
\bbp(Y_\infty>u)\le\Psi(u)
\le\frac{\bbp(Y_\infty>u)}{\bbp(Y_\infty>0)}.
\end{equation}
Thus an asymptotic for the perpetuity determines the order of $\Psi$ but not automatically its exact equivalent.

We next verify the hypotheses of
\cite[Thm.~1.1]{DamekKolodziejek2020}. Let
\[
S:=\sum_{T_i\le1}e^{-V_{T_i}}\xi_i,\qquad C_1:=c\int_0^1e^{-V_s}\diff s,
\]
so that $Q=S-C_1$. The Hult--Lindskog stochastic-integral theorem
\cite[Thm.~3.4 and Example~3.1]{HultLindskog2007} applies to the compound
Poisson claim process and the predictable c\`agl\`ad integrand $e^{-V_{s-}}$. Indeed, for some $\delta>0$, $\bbe[\sup_{0\le s\le1}e^{-(\beta+\delta)V_s}]<\infty$, and $\sup_{0\le s\le1}e^{-V_s}>0$ almost surely. The theorem yields
\begin{equation}
\label{eq:poisson_tail}
\bbp(S>u)\sim
\lambda\Bigl(\int_0^1\bbe[e^{-\beta V_s}]\diff s\Bigr)
\frac{\ell(u)}{u^\beta}
=\lambda\frac{\ell(u)}{u^\beta},
\end{equation}
because $\bbe[e^{-\beta V_s}]=1$ by $K(\beta)=0$. Also $\bbe[S^r]<\infty$ for every $r<\beta$: for $r<1$ use subadditivity, and for $r\ge1$ condition on $N_1=n$ and apply $(\sum_{i\le n}Z_i)^r\le n^{r-1}\sum_{i\le n}Z_i^r$. The discounts have moments of every order and all powers of $N_1$ are integrable.

Since $C_1$ has moments of all orders, the sandwich
\[
\bbp(S>(1+\delta)u)-\bbp(C_1>\delta u)
\le\bbp(Q>u)\le\bbp(S>u)
\]
and regular variation give, after $\delta\downarrow0$,
\begin{equation}
\label{eq:Q_tail}
\bbp(Q>u)\sim\lambda\ell(u)u^{-\beta}.
\end{equation}
Consequently $L_Q(u):=u^\beta\bbp(Q>u)\sim\lambda\ell(u)$ is slowly varying and $\bbe[Q_+^\beta]=\infty$ follows from $\tilde\ell(\infty)=\infty$. Moreover $Q_-\le C_1$, so $\bbe[Q_-^r]<\infty$ for every $r$, in particular for every $r<\beta$ as required by (B-1) of \cite{DamekKolodziejek2020}. The law of $\log M$ is non-arithmetic and $\mu_\beta\in(0,\infty)$. For (AB-1), fix $\eta\in(0,\beta)\cap(0,1]$, put $s=\beta-\eta$, and choose $p>1$ so close to one that $ps<\beta$. H\"older's inequality and $Q_+\le S$ give, with $p'=p/(p-1)$,
\[
\bbe[M^\eta Q_+^{\beta-\eta}]
\le(\bbe[M^{\eta p'}])^{1/p'}(\bbe[S^{ps}])^{1/p}<\infty .
\]
Theorem~1.1 of \cite{DamekKolodziejek2020} therefore yields
\begin{equation}
\label{eq:renewal_prediction}
\bbp(Y_\infty>u)
\sim\frac1{\mu_\beta}u^{-\beta}
\int_1^u\frac{\lambda\ell(s)}s\diff s
=\frac{\mu}{\beta}u^{-\beta}\tilde\ell(u),
\end{equation}
since $\lambda/\mu_\beta=\mu/\beta$. This agrees with Theorem~\ref{thm:main}. Together with \eqref{eq:paulsen_bounds}, the Damek--Ko\l odziejek result alone already implied $\Psi(u)\asymp u^{-\beta}\tilde\ell(u)$. The IDE analysis gives the asymptotic equivalence $\Psi(u)\sim\bbp(Y_\infty>u)$ and the resulting exact constant.

\begin{corollary}[Deficit at ruin]
\label{cor:deficit}
Under the hypotheses of Theorem~\ref{thm:main},
\begin{equation}
\label{eq:deficit_mean}
\bbe\bigl[\bar G(X_{\tau^u})\mid\tau^u<\infty\bigr]\longrightarrow1,
\qquad u\to\infty .
\end{equation}
Moreover, $|X_{\tau^u}|\to\infty$ in probability conditionally on $\{\tau^u<\infty\}$.
\end{corollary}

\begin{proof}
The first assertion follows by dividing \eqref{eq:paulsen_identity} by $\Psi(u)=\bbp(\tau^u<\infty)$ and using Theorem~\ref{thm:main} together with \eqref{eq:renewal_prediction}. For the second, note that $Y_\infty$ is unbounded below. Indeed, in $Y_\infty=MY'_\infty+Q$, Brownian paths with an arbitrarily deep early excursion and a bounded endpoint make $Q=-C_1$ arbitrarily negative on the no-claim event, while $M$ and the independent future $Y'_\infty$ can be restricted to compact sets with positive probability. Hence $\bar G(-A)<1$ for every $A>0$. Since $X_{\tau^u}\le0$ and $\bar G$ is nonincreasing,
\[
\bigl(1-\bar G(-A)\bigr)
\bbp\bigl(X_{\tau^u}\ge-A\mid\tau^u<\infty\bigr)
\le1-\bbe\bigl[\bar G(X_{\tau^u})\mid\tau^u<\infty\bigr]\to0 .
\]
Thus $X_{\tau^u}\to-\infty$ in conditional probability, which is the claimed deficit result.
\end{proof}

\section{The annuity model: a contrast in mechanisms}
\label{sec:annuity}

For the annuity model, $P_t=-ct+\sum_i\xi_i$: pensions are paid continuously and the jumps are positive. The IDE for $g=\Phi'$ becomes
\[
u^2g'(u)+(\gamma u-\alpha)g(u) =-\mu\int_0^\infty g(u+y)\bar F(y)\diff y .
\]
There is no downward-jump residue, and the convolution acts on the future of $g$. For $\kappa=1$, finite mean $\bbe[\xi]$, and full support $\operatorname{supp}F=(0,\infty)$, the viscosity formulation, uniqueness, and $C^2((0,\infty))$ regularity with boundary conditions $\Phi(0)=0$ and $\Phi(\infty)=1$ are established in
\cite{PromyslovViscosity2026,PromyslovViscosity2026arXiv}.

\begin{proposition}[A universal power bound for the annuity model]
\label{prop:annuity}
Let $\Gamma_\beta$ have the gamma distribution with shape $\beta$ and unit scale. For every distribution of the positive jumps,
\begin{equation}
\label{eq:annuity_bound}
\Psi(u)\le\bbp\bigl(\Gamma_\beta\le\alpha/u\bigr)
\sim\frac{\alpha^\beta}{\Gamma(\beta+1)}u^{-\beta},
\qquad u\to\infty .
\end{equation}
In particular, $\limsup_{u\to\infty}u^\beta\Psi(u)<\infty$.
\end{proposition}

\begin{proof}
The reserve has the representation
\[
X_t=e^{V_t}\left(u-c\int_0^te^{-V_s}\diff s +\sum_{T_i\le t}e^{-V_{T_i}}\xi_i\right).
\]
Since the jumps are nonnegative, ruin requires $c\int_0^\infty e^{-V_s}\diff s\ge u$. Now $-V_s$ has drift $-\tilde\sigma^2\beta/2$ and volatility $\tilde\sigma$ after reflection of $W$. Dufresne's identity
\cite{Dufresne1990} therefore gives
\[
\int_0^\infty e^{-V_s}\diff s
\stackrel{d}=\frac{2}{\tilde\sigma^2\Gamma_\beta},
\]
where the shape is $2(\tilde\sigma^2\beta/2)/\tilde\sigma^2=\beta$ and the scale is one. Consequently,
\[
\Psi(u)\le\bbp\left(\frac{2c}{\tilde\sigma^2\Gamma_\beta}\ge u\right)
=\bbp(\Gamma_\beta\le\alpha/u),
\]
and the gamma density at zero gives the asymptotic equivalence.
\end{proof}

Thus heavy positive jumps cannot produce a tail fatter than the pure power bound in \eqref{eq:annuity_bound}, in contrast with the critical logarithmic correction in Theorem~\ref{thm:main}. The exact power asymptotic $\Psi(u)\sim C_\infty u^{-\beta}$ in the Brownian annuity model is known under $\bbe[\xi^\beta]<\infty$ \cite[Thm.~1.1]{KP2020} and under $\bbe[\xi]<\infty$ \cite[Thm.~1.1]{PromyslovAnn2026}; two-sided power bounds in the more general Sparre Andersen setting are given in
\cite[Thm.~2.2]{KPro2023}. The universal argument above does not provide
a matching lower bound when $\bbe[\xi^\beta]=\infty$; that lower-bound question remains open.

\section{A two-sided model under explicit analytic hypotheses}
\label{sec:mixed}

Consider $P_t=ct+\sum_{i=1}^{N_t}\xi_i$, where $c>0$ and the jumps may have either sign. Keep $\gamma>1$, $\beta=\gamma-1$, and define the
\emph{defective} tails
\[
\bar F_-(u):=\bbp(\xi<-u),\qquad
\bar F_+(u):=\bbp(\xi>u),\qquad u\ge0 .
\]
If $\bar F_-^{\rm cond}$ is the conditional tail given a negative jump, then $\bar F_-=p_-\bar F_-^{\rm cond}$ with $p_-=\bbp(\xi<0)$.

For a $C^2$ survival function, It\^o's formula and integration by parts give, for $g=\Phi'$,
\begin{equation}
\label{eq:ide_mixed}
u^2g'(u)+(\gamma u+\alpha)g(u)
=\mu\bigl[\Phi(0+)\bar F_-(u)+(B_-g)(u)-(A_+g)(u)\bigr],
\end{equation}
where
\[
(B_-g)(u):=\int_0^ug(u-y)\bar F_-(y)\diff y,\qquad (A_+g)(u):=\int_0^\infty g(u+y)\bar F_+(y)\diff y .
\]
Multiplying by $u^{\gamma-2}e^{-\alpha/u}$ and integrating over $(0,u)$ yields
\begin{equation}
\label{eq:volterra_mixed}
u^\gamma e^{-\alpha/u}g(u)
=\mu\int_0^ut^{\gamma-2}e^{-\alpha/t}
\bigl[\Phi(0+)\bar F_-(t)+(B_-g)(t)-(A_+g)(t)\bigr]\diff t .
\end{equation}
This is not a forward Volterra equation because $A_+g$ depends on the future. Accordingly, the required regularity properties are stated as hypotheses.

\begin{theorem}[Conditional mixed critical case]
\label{thm:mixed}
Let $c>0$ and $\gamma>1$. Assume that the survival function $\Phi:(0,\infty)\to[0,1]$ belongs to $C^2((0,\infty))$, satisfies
\eqref{eq:ide_mixed}, $g:=\Phi'\ge0$, and has the boundary behavior
\[
\Phi(0+)\in[0,1],\qquad \Phi(\infty)=1,\qquad
\lim_{t\downarrow0}t^\gamma e^{-\alpha/t}g(t)=0 .
\]
In particular, $\int_0^\infty g=1-\Phi(0+)\le1$. Assume that
\[
\bar F_-(u)\sim\ell(u)u^{-\beta},\qquad
\tilde\ell(u)=\int_1^u\ell(s)s^{-1}\diff s\to\infty,
\]
with $\ell$ slowly varying, and that
\begin{equation}
\label{eq:positive_moment}
\bbe[(\xi^+)^\delta]<\infty\qquad\text{for some }\delta>0.
\end{equation}
Then
\begin{equation}
\label{eq:mixed_main}
\Psi(u)\sim\frac{\mu}{\beta}u^{-\beta}\tilde\ell(u),
\qquad \mu=\frac{2\lambda}{\tilde\sigma^2}.
\end{equation}
For a conditional downward tail, the right-hand side contains $p_-\tilde\ell_{\rm cond}$.
\end{theorem}

\begin{proof}
For $u\ge1$ put $\ell_-(u):=u^\beta\bar F_-(u)$. Then $\ell_-\sim\ell$ and, because the integrals diverge, $\tilde\ell_-\sim\tilde\ell$. Dropping the nonpositive term $-\mu A_+g$ in \eqref{eq:volterra_mixed} gives the integral inequality
\eqref{eq:apriori_assumption}, with $\bar F_-$ and $\ell_-$ in place of
$\bar F$ and $\ell$. Lemma~\ref{lem:apriori} therefore gives
\begin{equation}
\label{eq:mixed_apriori}
w(u):=u^\gamma g(u)=O(\tilde\ell_-(u))=O(\tilde\ell(u)).
\end{equation}
The proof of Lemma~\ref{lem:conv} then yields
\begin{equation}
\label{eq:mixed_downward}
\Phi(0+)\bar F_-(u)+(B_-g)(u)=\bar F_-(u)(1+o(1)).
\end{equation}

To estimate $A_+g$, put $J_+(u):=\int_0^u\bar F_+(y)\diff y$ and split at $y=u$. By \eqref{eq:mixed_apriori},
\[
\int_0^ug(u+y)\bar F_+(y)\diff y
=O\bigl(u^{-\gamma}\tilde\ell(u)J_+(u)\bigr),
\]
and
\[
\int_u^\infty g(u+y)\bar F_+(y)\diff y
\le\bar F_+(u)\int_{2u}^\infty g(z)\diff z
=O\bigl(\bar F_+(u)u^{-\beta}\tilde\ell(u)\bigr).
\]
Condition \eqref{eq:positive_moment} gives $\bar F_+(u)=O(u^{-\delta})$. Choosing $\eta\in(0,\min\{1,\delta\})$ gives $J_+(u)=O(u^{1-\eta})$. Hence
\[
\frac{\tilde\ell(u)J_+(u)}{u\ell(u)}
=O\Bigl(\frac{\tilde\ell(u)}{u^\eta\ell(u)}\Bigr)\to0,
\qquad
\frac{\bar F_+(u)\tilde\ell(u)}{\ell(u)}
=O\Bigl(\frac{\tilde\ell(u)}{u^\delta\ell(u)}\Bigr)\to0,
\]
because $\ell$ and $\tilde\ell$ are slowly varying. Thus $(A_+g)(u)=o(\bar F_-(u))$. Combining this with
\eqref{eq:mixed_downward}, the forcing in \eqref{eq:volterra_mixed} is
$\bar F_-(u)(1+o(1))$. The integration used for Theorem~\ref{thm:main} now gives $g(u)\sim\mu u^{-\gamma}\tilde\ell(u)$ and then \eqref{eq:mixed_main}.
\end{proof}

\begin{remark}[Scope of the positive-jump condition]
The proof uses only the two limits
\[
\frac{\tilde\ell(u)J_+(u)}{u\ell(u)}\to0,
\qquad
\frac{\bar F_+(u)\tilde\ell(u)}{\ell(u)}\to0 .
\]
Condition \eqref{eq:positive_moment} is a convenient sufficient one. To show why a restriction is needed for this argument, suppose heuristically $\ell\equiv1$ and $\bar F_+(u)\sim1/\ln u$. The ansatz $g(u)\sim K_{\rm h}u^{-\beta-1}\ln u$ gives, after $y=ux$,
\[
(A_+g)(u)\sim K_{\rm h}u^{-\beta}
\int_0^\infty(1+x)^{-\beta-1}\diff x
=\frac{K_{\rm h}}\beta u^{-\beta}.
\]
A formal balance in \eqref{eq:volterra_mixed} then gives $K_{\rm h}=\mu\beta/(\beta+\mu)$, so that $\Psi(u)\sim(K_{\rm h}/\beta)u^{-\beta}\ln u$ with the constant $\mu/(\beta+\mu)$. In this example $\bbe[\log^+\xi^+]=\infty$, so the associated infinite perpetuity and the renewal comparison require an additional truncation. The computation itself is formal.
\end{remark}

\begin{remark}[Renewal comparison for the mixed model]
For a renewal cross-check, assume the stronger condition
\[
\bbe[(\xi^+)^r]<\infty\qquad\text{for \emph{all} }r<\beta .
\]
Write $Q=S_--S_+-C_1$, where $S_\mp$ are the discounted sums over the negative and positive jumps on $[0,1]$. Conditionally on $V$, the marked Poisson streams make $S_-$ independent of $(S_+,C_1)$, and
\[
\bbp(S_->u\mid V)\sim
\lambda\int_0^1e^{-\beta V_s}\diff s\;\ell(u)u^{-\beta}.
\]
Since $\bbp(Q>u)\le\bbp(S_->u)$ and, for every $K>0$,
\[
\bbp(Q>u)\ge\bbe\!\left[\bbp(S_->u+K\mid V)
\bbp(S_++C_1\le K\mid V)\right],
\]
Fatou's lemma, regular variation, and $K\to\infty$ give $\bbp(Q>u)\sim\lambda\ell(u)u^{-\beta}$. This tail argument uses neither the positive-jump moments nor a tail sandwich for $S_+$; finiteness of $S_+$ is automatic under the moment condition above. Those moments are used only for
\[
\bbe[Q_-^r]\le\bbe[(S_++C_1)^r]<\infty,\qquad r<\beta,
\]
as required in (B-1) of \cite{DamekKolodziejek2020}. The remaining hypotheses are checked as in Section~\ref{sec:renewal}, yielding the perpetuity asymptotic \eqref{eq:renewal_prediction} and, through
\eqref{eq:paulsen_bounds}, the same order for ruin. The exact ruin
equivalence is supplied by Theorem~\ref{thm:mixed}.
\end{remark}

\section{Numerical illustration}
\label{sec:numerics}

Take the pure Pareto boundary $\bar F(u)=u^{-\beta}$ for $u\ge1$, with $\kappa=1$, $a=0.27$, $\sigma=0.6$, $r=0$, $c=0.5$, and $\lambda=1$. Then $\gamma=1.5$, $\beta=0.5$, $\mu/\beta=100/9=11.1111\ldots$, and $V_t=0.09t+0.6W_t$. The leading prediction is $\Psi(u)\sim(100/9)u^{-1/2}\ln u$, and Proposition~\ref{prop:second} applies with $c_0=1$.

The Monte Carlo code simulates $2\times10^6$ paths of the claim-time skeleton of
\[
Y_t=\sum_{T_i\le t}e^{-V_{T_i}}\xi_i-c\int_0^te^{-V_s}\diff s .
\]
It uses seed $20261017$, the trapezoidal rule for the premium integral on each interclaim interval, and the same paths for all five levels. The hitting events are nested, so the estimators at different levels are positively correlated; the reported standard errors are marginal binomial standard errors. A numerical control calculation gives a relative bias of about $3\times10^{-6}$ from the trapezoidal premium rule at $\ln u=12$.

Paths are stopped after processing the first claim time $T$ with $V_T\ge80$; there is also a cap of $4000$ claim times. The truncation error admits a bound uniform in $u$. The stopping time $T$ depends only on $(V,N)$, and $T\ge T_1$. Conditionally on $(V,N)$ and $\xi_2,\xi_3,\ldots$, the variable $Y_T$ equals $e^{-V_{T_1}}\xi_1$ plus a constant, and the density of $\xi_1$ is bounded by $\beta$. Therefore, for all $a$ and $w>0$,
\[
\bbp(a<Y_T<a+w)\le\beta w\,\bbe[e^{V_{T_1}}]
=\frac{\beta\lambda}{\lambda-\tilde a}w,
\]
where $\tilde a=0.27<\lambda=1$. On $\{\tau^u>T\}$, the probability of later ruin is $\Psi(X_T)$ with $X_T=e^{V_T}(u-Y_T)$ and $V_T\ge80$. Splitting according to $X_T\ge x_0$ and $0<X_T<x_0$ gives, for every $x_0>0$,
\begin{equation}
\label{eq:truncation}
\bbp(\text{missed ruin})
\le\Psi(x_0)+\frac{\beta\lambda}{\lambda-\tilde a}x_0e^{-80}.
\end{equation}
Dropping the premiums and using subadditivity for $0<r<\beta$ yields
\[
\Psi(x_0)\le x_0^{-r}\frac{\lambda\bbe[\xi^r]}{-K(r)},
\qquad \bbe[\xi^r]=\frac{\beta}{\beta-r}.
\]
For $r=0.46$ and $x_0=e^{60}$, the right-hand side of
\eqref{eq:truncation} is at most $5.4\times10^{-9}$ for every $u$, far
below the Monte Carlo standard errors. A normal approximation for the claim-time cap gives a probability of about $1.5\times10^{-13}$ of reaching $4000$ claims before $V\ge80$.

For a deterministic check, equation \eqref{eq:volterra} was solved on a logarithmic grid. The convolution uses the cell average of $g$ and exact integration of its kernel, while the forcing is interpolated linearly within each cell; the outer cell integrals use six-point Gauss--Legendre quadrature. The tail beyond $\ln u=45$ was fitted by $u^\gamma g(u)=A\ln u+B$. The resulting scheme is second order, and its relative discretization error at $h=0.0025$ is about $4\times10^{-6}$. Table~\ref{tab:numerics} displays grid-converged reference values to about six significant digits. The fitted tail satisfies $A\Phi(0+)=\mu$ to relative accuracy $4\times10^{-7}$. At $\ln u=40$, the extrapolated tail beyond $\ln u=45$ contributes about $9\%$ of the computed ruin probability.

\begin{table}[ht]
\centering
\caption{Monte Carlo estimates (with one marginal standard error) and the
deterministic Volterra solution. Dashes indicate levels not simulated by
Monte Carlo.}
\label{tab:numerics}
\begin{tabular}{rll}
\hline\noalign{\smallskip}
$\ln u$ & Monte Carlo $\Psi\pm\mathrm{s.e.}$ & Volterra $\Psi$ \\
\noalign{\smallskip}\hline\noalign{\smallskip}
12 & $0.17555\pm0.000269$ & $0.175615$ \\
15 & $0.057029\pm0.000164$ & $0.0572280$ \\
18 & $0.016780\pm0.0000908$ & $0.0168627$ \\
21 & $0.0045965\pm0.0000478$ & $0.00467945$ \\
24 & $0.0012320\pm0.0000248$ & $0.00124888$ \\
30 & --- & $8.25711\times10^{-5}$ \\
40 & --- & $7.85377\times10^{-7}$ \\
\noalign{\smallskip}\hline
\end{tabular}
\end{table}

\begin{figure}[ht]
\centering
\includegraphics[width=\textwidth]{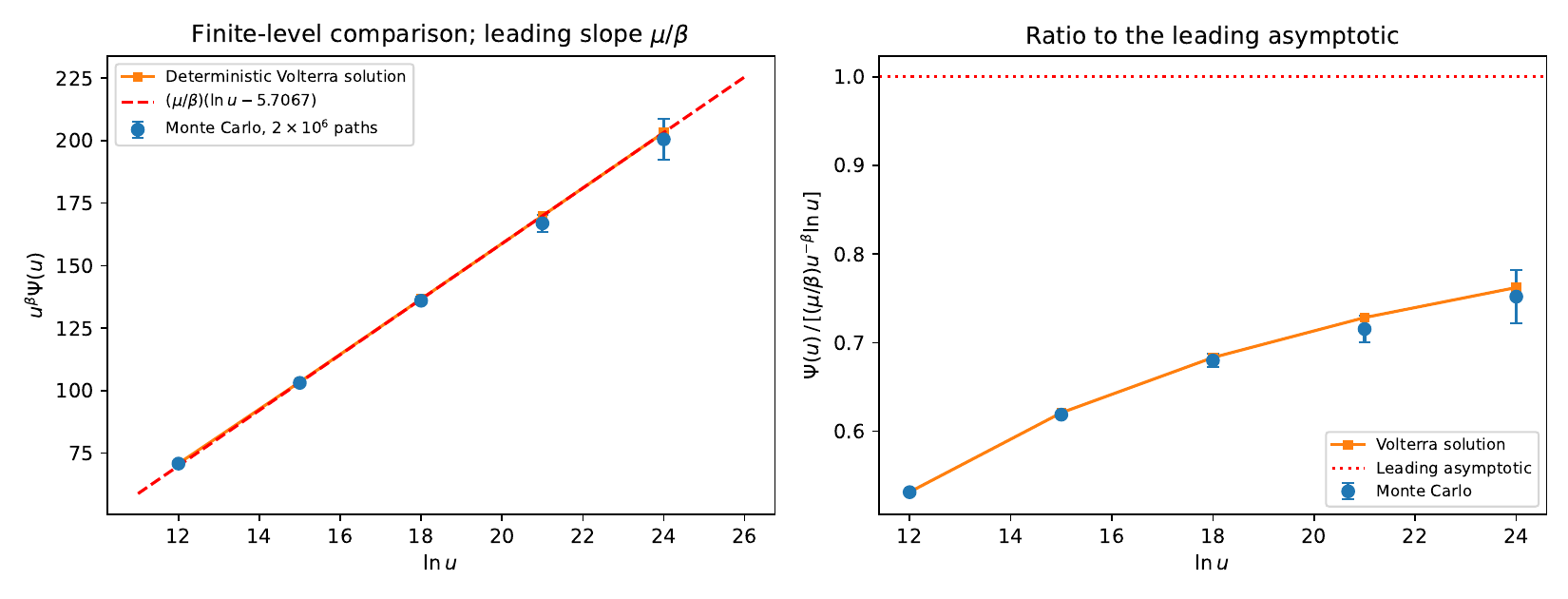}
\caption{Finite-level comparison for $\bar F(u)=u^{-0.5}$. Left:
$u^\beta\Psi(u)$ for Monte Carlo and the deterministic Volterra solution,
with the second-order line $(\mu/\beta)(\ln u-5.7067)$. Right: ratios to
the leading asymptotic. Error bars are $\pm2$ marginal Monte Carlo
standard errors; estimates at different levels are correlated.}
\label{fig:critical}
\end{figure}

The deterministic residual $u^\beta\Psi(u)-(\mu/\beta)\ln u$ equals $-63.406$, $-63.408$, and $-63.408$ at $\ln u=24,30,40$, respectively. Its computed limit is $-63.408$, and the corresponding computed constants in Proposition~\ref{prop:second} are
\[
C_H\approx-42.815,\qquad c_1\approx-5.7067.
\]
Thus the numerical second-order approximation is
\begin{equation}
\label{eq:second_order_numeric}
\Psi(u)\approx\frac{100}{9}u^{-1/2}(\ln u-5.7067).
\end{equation}
The ratio to the leading asymptotic increases from $0.5314$ at $\ln u=12$ to $0.7622$ at $24$ and $0.8573$ at $40$ in the deterministic solution. The joint $\chi^2$ statistic of the five Monte Carlo deviations, computed with the covariance of nested binomial events, is $3.99$ on $5$ degrees of freedom ($p\approx0.55$).


\end{document}